\documentclass[12pt]{amsart}
\usepackage{amssymb}
\usepackage[T1]{fontenc}
\usepackage[sc]{mathpazo}
\usepackage{enumerate}
\newcommand{\C}{{\mathbb{C}}}
\newcommand{\R}{{\mathbb{R}}}

\newcommand{\N}{{\mathbb{N}}}
\newcommand{\Z}{{\mathbb{Z}}}
\renewcommand{\P}{\mathbb{P}}

\DeclareMathOperator{\Hom}{Hom}

\DeclareMathOperator{\spn}{span}

\newcommand{\algebraicInterior}{\circ}
\newcommand{\nonnegativeLocus}{\mathcal{X}}
\newcommand{\pointBelow}[1]{{#1}^\prime}
\newcommand{\A}{\mathcal{A}}
\newcommand{\Ah}{\hat{\mathcal{A}}}
\newcommand{\x}{\mathsf{x}}
\renewcommand{\t}{\mathsf{t}}

\newcommand{\y}{\mathsf{y}}
\newcommand{\intersect}{\cap}
\renewcommand{\subset}{\subseteq}

\renewcommand{\epsilon}{\varepsilon}
\newcommand{\Polya}{P\'olya}

\newtheorem{theorem}{Theorem}[section]
\newtheorem{proposition}[theorem]{Proposition}
\newtheorem{lemma}[theorem]{Lemma}
\newtheorem{corollary}[theorem]{Corollary}

\theoremstyle{definition}
\newtheorem{definition}[theorem]{Definition}

\theoremstyle{remark}
\newtheorem{remark}[theorem]{Remark}

\begin{document}

\title[Higher-degree uniform denominators]{Higher-degree uniform denominators for a toric extension of P\'olya's Positivstellensatz}

\author{Colin Tan}

\author{Wing-Keung To}
\address{\textit{Corresponding author:} Wing-Keung To\\
Department of Mathematics, National University of Singapore,\\
10 Lower Kent Ridge Road, Singapore 119076}
\email{mattowk@nus.edu.sg}

\date{}


\begin{abstract}
Let $\A \subset \Z^n$ be a nonempty finite set of lattice points, and let $r$ be an $n$-variate Laurent polynomial with only positive coefficients and with its set of monomial exponents equal to
the $e$-fold Minkowski sum $e \cdot \A$ for 
some $e \geq 1$.  Let $p$ be an 
$n$-variate Laurent polynomial with real coefficients and with its monomial exponents lying in $d \cdot \A$ for some $d \geq 0$.  We show that if $p$ is strictly $\A$-copositive, then for all sufficiently large integers $m \ge 0$, the Laurent polynomial $r^m p$ has only positive coefficients and has its set of monomial exponents equal to $(me + d) \cdot \A$. 
This result simultaneously generalises a recent toric Positivstellensatz of Baldi, Sinn, Telek, and Weigert (which corresponds to the case when $e = 1$) and the positive-coefficient case of a Positivstellensatz of Scheiderer--Tan (which corresponds to the case when $\A$ is the standard $\Z$-basis of $\Z^n$).  A key step in our proof is the formulation of a Graded Archimedean Representation Theorem for graded commutative $\R$-algebras.  This result is deduced via homogeneous localization from a module-theoretic Archimedean Representation Theorem. 
\end{abstract}

\maketitle

%===================================================================%
\section{Introduction and Main Result}
\label{sec:intro}
%===================================================================%

A foundational result in real algebraic geometry is \Polya's Positivstellensatz \cite{Polya1928}: if a real form $p \in \R[\x] := \R[x_1, \dots, x_n]$ is strictly positive on $\R_+^{n} \setminus \{0\}$, then $(x_1 + \dots + x_n)^m p$ has strictly positive coefficients for all sufficiently large integers $m$. 
Here $\R_+:=\{x\in\R\,\big|\,x\geq 0\}$ denotes the set of nonnegative real numbers, whose $n$-fold Cartesian product
$\R_+^{n}$ is the closed positive orthant in $\R^{n}$, and $0$ also denotes the origin in $\R^{n}$.
\Polya's theorem has been generalized in two distinct directions: by replacing $x_1 + \dots + x_n$ with a higher-degree uniform denominator $r$, and by replacing $\R_+^{n}$ with the cone over the nonnegative part of a real projective toric variety.

In the first direction, let $\R[\x]_k\subseteq \R[\x]$ denote the vector space of degree-$k$ real forms, where $k \in \N := \{0,1, 2, \dots\}$, and let $\R_+[\x]_k \subset \R[\x]_k$ be the cone of forms with nonnegative coefficients. 
%(In this paper, all cones in a vector space  are convex and contain the origin.) 
Its interior $\R_+[\x]_k^\algebraicInterior$ consists of those forms $f = \sum_{|\alpha| = k} c_\alpha \x^\alpha$ with \emph{strictly positive coefficients}, i.e., $c_\alpha > 0$ for all $\alpha=(\alpha_1,\dots,\alpha_n) \in \N^{n}$ with $|\alpha|:= \alpha_1+\dots+\alpha_n= k$. (Throughout this paper, for a finite-dimensional vector space $V$, we denote by $W^\circ$ the interior of a subset $W \subset V$ with respect to the euclidean topology on $V$.)  
Scheiderer--Tan \cite[Theorem 1.1]{ScheidererTan2017} characterized all higher-degree uniform denominators for forms strictly positive on $\R_+^{n} \setminus \{0\}$; when the uniform denominator itself has strictly positive coefficients, their result reads as follows:

\begin{theorem}[{Scheiderer--Tan \cite{ScheidererTan2017}}]
\label{thm:ST_special}
Let $e \ge 1$ and $r \in \R[\x]_e$ have strictly positive coefficients.
%$r \in \R_+[\x]_e^\algebraicInterior$. 
For every $d \in \N$ and every form $p \in \R[\x]_d$ satisfying $p(\x) > 0$ on $\R_+^{n} \setminus \{0\}$, there exists $m_0 \in \N$ such that 
$r^m p$ has strictly positive coefficients 
%$r^m p \in \R_+[\x]_{me + d}^\algebraicInterior$ 
for all integers $m \ge m_0$.
\end{theorem}

In the second direction, let $\A \subset \Z^n$ be a nonempty finite set of lattice points. For each $k \in \N$, let 
    $k \cdot \A := \left\{ \sum_{i=1}^k a_i \in \Z^n : a_1, \dots, a_k \in \A \right\}$
denote the $k$-fold Minkowski sum of $\A$. (In particular, $0 \cdot \A := \{0\}$.) Inside the Laurent polynomial ring $\R[\t^{\pm 1}] := \R[t_1^{\pm 1}, \dots, t_n^{\pm 1}]$ (where $\t^b := t_1^{b_1} \cdots t_n^{b_n}$ for $b \in \Z^n$), consider the finite-dimensional vector subspace 
\begin{equation}\label{eq:defRtA}
\R[\t^{k \cdot \A}] := \{ \sum_{b \in k \cdot \A} c_b \t^b : c_b \in \R \}
\end{equation}
and the nonnegative coefficient cone $\R_+[\t^{k \cdot \A}] := \{ \sum_{b \in k \cdot \A} c_b \t^b : c_b \in \R_+ \}$. Its Euclidean interior is
\begin{equation}\label{eq:defRtAinterior}
    \R_+[\t^{k \cdot \A}]^\algebraicInterior = \left\{ \sum_{b \in k \cdot \A} c_b \t^b : c_b > 0 \text{ for all } b \in k \cdot \A \right\},
\end{equation}
whose elements are said to have \emph{strictly positive coefficients on $k \cdot \A$}. Following Baldi, Sinn, Telek, and Weigert \cite{ToricPolya}, we consider the \emph{sparse copositive cone} in $\R[\t^{k \cdot \A}] $ given by
%pointwise positivity with respect to $\A$ may be defined in terms of the \emph{sparse copositive cone} 
\begin{equation}\label{eqn: CkAdef}
\mathcal{C}_{k \cdot \A} := \{ f \in \R[\t^{k \cdot \A}] : f(\t) \ge 0 \text{ for all } \t \in (\R_{+}^n)^\algebraicInterior \}.
\end{equation} 
%(here $\R_{>0}^n=$):
Note that $\R_+[\t^{k \cdot \A}] \subset \mathcal{C}_{k \cdot \A}$.

\begin{definition}[{\cite[Proposition 2.6(i)]{ToricPolya}}]
\label{def:A_copositive_intro}
A Laurent polynomial $f \in \R[\t^{k \cdot \A}]$ is said to be \emph{strictly $\A$-copositive} if $f \in \mathcal{C}_{k \cdot \A}^\algebraicInterior$, the interior of $\mathcal{C}_{k \cdot \A}$ in $\R[\t^{k \cdot \A}]$.
\end{definition}

As shown in \cite[Proposition 2.6]{ToricPolya}, $f \in \mathcal{C}_{k \cdot \A}^\algebraicInterior$ if and only if its induced homogeneous function $\hat{f}$ is strictly positive on the nonnegative part $(X_\A)_{\ge 0}$ of the projective toric variety $X_\A \subset \P(\R^\A)$ (see also Proposition~\ref{prop:copositive_char} below for details). Using the Kadison--Dubois Representation Theorem \cite{Krivine1964a, Krivine1964b} (see \cite[Theorem 5.4.4]{Marshall2008}, \cite[Theorem 5.2.8]{PrestelDelzell2001}, and \cite[Corollary 5.3.3]{Scheiderer2024} for textbook presentations), Baldi--Sinn--Telek--Weigert proved the following result:

\begin{theorem}[{Baldi--Sinn--Telek--Weigert \cite[Theorem 3.6 (i) $\implies$ (ii)]{ToricPolya}}]
\label{thm:BSTW}
Let $\A \subset \Z^n$ be a nonempty finite set of lattice points. For every $d \in \N$ and every $p \in \R[\t^{d \cdot \A}]$, if $p$ is strictly $\A$-copositive, then there exists $m_0 \in \N$ such that 
$(\sum_{a \in \A} \t^a)^m p $ has strictly positive coefficients on $(m+d) \cdot \A$
%$(\sum_{a \in \A} \t^a)^m p \in \R_+[\t^{(m+d) \cdot \A}]^\algebraicInterior$ 
for all integers $m \ge m_0$.
%all integers $m \ge m_0$.
\end{theorem}

In this regard, it is interesting and natural to ask the following question:  
Can a Positivstellensatz similar to Theorem~\ref{thm:BSTW} still hold if the uniform denominator $\sum_{a \in \A} \t^a \in \R[\t^\A]$ is replaced by a more general Laurent polynomial in $\R[\t^{e \cdot \A}]$ having strictly positive coefficients on $e \cdot \A$ with $e \ge 1$? (Note that this question is meaningful only if $e\geq 1$, since the case when $e=0$ corresponds to the situation where $r$ is a constant.)

Our main result in this paper gives an affirmative answer to the above question and provides a simultaneous generalization of Theorem~\ref{thm:ST_special} and Theorem~\ref{thm:BSTW} as follows:

%In this paper, we answer this question affirmatively. Via a generalisation of the Kadison--Dubois Representation Theorem to modules over commutative $\R$-algebras due to Tan \cite{Tan2025}, we prove a simultaneous generalization of Theorems~\ref{thm:ST_special} and \ref{thm:BSTW}:

\begin{theorem}[Main Result]
\label{thm:main}
Let $\A \subset \Z^n$ be a nonempty finite set of lattice points, let $e \ge 1$, and let $r \in \R[\t^{e \cdot \A}]$
have strictly positive coefficients on $e \cdot \A$.
%$r \in \R_+[\t^{e \cdot \A}]^\algebraicInterior$. 
For every $d \in \N$ and every $p \in \R[\t^{d\cdot \A}]$, if $p$ is strictly $
\A$-copositive, then there exists $m_0 \in \N$ such that 
$r^m p $ has strictly positive coefficients on $(me + d) \cdot \A$ for all integers $m \ge m_0$.
%for all integers $m \ge m_0$.
%\[ r^m p \in \R_+[\t^{(me + d) \cdot \A}]^\algebraicInterior.\]
\end{theorem}

We remark that Theorem~\ref{thm:main} recovers Theorem~\ref{thm:BSTW} upon setting $e = 1$. To see that Theorem~\ref{thm:main} also recovers Theorem~\ref{thm:ST_special}, we take $\A = \{e_1, \dots, e_n\} \subset \Z^n$, where $\{e_1, \dots, e_n\}$ is the standard basis of $\Z^n$. Then $k \cdot \A = \{\beta \in \N^n : |\beta| = k\}$, so that $\R[\t^{k\cdot \A}] = 
\R[\x]_k$ and $\R_+[\t^{k\cdot \A}]^\algebraicInterior = 
\R_+[\x]_k^\algebraicInterior$, while $\mathcal{C}_{d \cdot \A}^\algebraicInterior$ coincides with the set of degree-$d$ forms strictly positive on $\R_+^{n} \setminus \{0\}$ (cf. Proposition \ref{prop:copositive_char}).

We remark that if $e \mid d$, then Theorem \ref{thm:main} 
in this special case reduces to the case when $e=1$, and thus it 
can be deduced from the Kadison--Dubois Representation Theorem as done in Theorem \ref{thm:BSTW}. To handle the general case where there is no divisibility condition on $e$ and $d$, we use a generalisation of the Kadison--Dubois Representation Theorem from commutative $\R$-algebras to modules over commutative $\R$-algebras \cite{Tan2025} (stated as Theorem \ref{thm:tan_ungraded} below). In fact, we first deduce from Theorem \ref{thm:tan_ungraded} a Graded Archimedean Representation Theorem for graded commutative $\R$-algebras (see Theorem \ref{thm:graded_rep}) via homogeneous localization of a shifted graded module at the uniform denominator. This Graded Archimedean Representation Theorem should be of some independent interest, and it plays a key role in our proof of Theorem \ref{thm:main}. 
%is then a special case of Theorem \ref{thm:graded_rep}.

This paper is organized as follows. Section~\ref{sec:preliminaries} reviews the graded toric semigroup algebra associated to $\A$ and the corresponding real projective toric variety $X_\A$. In Section~\ref{sec:graded_rep}, we recall the ungraded module representation theorem of \cite{Tan2025} and use it to establish the Graded Archimedean Representation Theorem (Theorem~\ref{thm:graded_rep}). Finally, we complete the proof of Theorem~\ref{thm:main} in Section~\ref{sec:proof_main}.

%===================================================================%
\section{Preliminaries from Toric Geometry}
\label{sec:preliminaries}
%===================================================================%

In this section, we review some background results in toric geometry, which are taken mostly from
\cite{ToricPolya}.

Let $\A \subset \Z^n$ be a nonempty finite set of lattice points. For $k\in\N$, recall from  \eqref{eq:defRtA} the vector space of Laurent polynomials $\R[\t^{k \cdot \A}]$ associated to $k \cdot \A$,
the 
$k$-fold Minkowski sum of $\A$.   (As mentioned in 
Section \ref{sec:intro}, we adopt the standard convention that $0\cdot \A=\{0\}$.) 
Since $\R[\t^{k \cdot \A}]$ and $\R[\t^{k' \cdot \A}]$ may intersect nontrivially in $\R[\t^{\pm 1}]$ for $k \neq k'$, we introduce a homogenizing variable $u$ of degree $1$ and consider the set of lattice points $\Ah := \A \times \{1\} \subset \Z^{n+1}$. Inside $\R[\t^{\pm 1}, u]$ and for each $k \in \N$, define the subspace $R_k$ and cone $P_k$ given by
\begin{equation}\label{eq:RtPtdef}
%\label{eq:Rk_Pk_toric}
    R_k := u^k \R[\t^{k \cdot \A}] 
   = 
    \spn_\R \{ u^k \t^b : b \in k \cdot \A \}, \quad P_k := u^k \R_+[\t^{k \cdot \A}] \subset R_k
\end{equation}
(in particular, we have $R_0=\R$ and $P_0=\R_+$).  
Since $(k \cdot \A) + (l \cdot \A) = (k + l) \cdot \A$, we have $R_k \cdot R_l:= \spn_\R \{ f\cdot g : f\in R_k,~g\in R_l\} = R_{k+l}$ and $P_k \cdot P_l:=\spn_{\R_+} \{ f\cdot g : f\in P_k,~g\in P_l\}    \subset P_{k+l}$. Thus upon letting
\begin{equation}
\label{eq:R_and_P_toric}
    R := \bigoplus_{k=0}^\infty R_k 
    \cong
    %= 
    \R[\N \Ah] \quad \text{and} \quad P := \bigoplus_{k=0}^\infty P_k 
    \cong
    %= 
    \R_+[\N \Ah],
\end{equation}
we get an $\N$-graded
%a $\Z_{\ge 0}$-graded 
%integral domain 
$\R$-algebra $R$ generated in degree $1$ by $\{u \t^a : a \in \A\}$, equipped with an $\N$-graded
%a $\Z_{\ge 0}$-graded 
$\R_+$-subsemialgebra $P$.

Let $\R^\A$ be the Euclidean space endowed with Euclidean coordinates $\y = (y_a)_{a \in \A}$ (so that $\dim_{\R}\R^\A=|\A|$, the cardinality of $\A$).  Let $\pi : \R^\A \setminus \{0\} \to \P(\R^\A)$, $\y \mapsto [\y] = [y_a : a \in \A]$, be the canonical projection map onto the associated projective space $ \P(\R^\A)$. The \emph{real affine toric variety} $Y_{\Ah} \subset \R^\A$ is the Zariski closure of the image of the monomial map
\begin{equation}
\label{eq:monomial_map}
    \varphi_{\Ah} : (\R^\ast)^n \times \R^\ast \to \R^\A, \qquad (\t, u) \mapsto (u \t^a)_{a \in \A},
\end{equation}
and $X_\A := \pi(Y_{\Ah} \setminus \{0\}) \subset \P(\R^\A)$ is the \emph{real projective toric variety} associated to $\A$ \cite[Chapter 2]{CLS2011}. Their nonnegative parts are
\begin{equation}\label{eq: nonnegpartsXYXdef}
    (Y_{\Ah})_{\ge 0} := Y_{\Ah} \intersect \R_+^\A \quad \text{and} \quad (X_\A)_{\ge 0} := \pi\big((Y_{\Ah})_{\ge 0} \setminus \{0\}\big),
\end{equation}
where $\R_+^\A $ denotes the closed positive orthant of $\R^\A $.  
Note that $(Y_{\Ah})_{\ge 0}$ coincides with the Euclidean closure of $\varphi_{\Ah}(\R_{>0}^n \times \R_{>0})$ in $\R^\A$. Here $\R_{>0}^n=(\R_{+}^n)^\circ
$ is the open positive orthant of $\R^n$, etc.

Let $\R[\y] := \R[y_a : a \in \A]$.  Then $\displaystyle \R[\y]=\bigoplus_{k=0}^\infty \R[\y]_k$ forms 
an $\N$-graded
%a $\Z_{\ge 0}$-graded 
ring, where $\R[\y]_k$ denotes the vector subspace of homogeneous polynomials of degree $k$ in the $y_a$'s. Consider the surjective graded $\R$-algebra homomorphism $\pi_\A : \R[\y] \to R$, $y_a \mapsto u \t^a$. Its kernel $I_{\Ah} := \ker(\pi_\A)$ is the homogeneous prime toric ideal generated by binomials (the proof of this statement (over $\R$) follows mutatis mutandis as in the case over $\C$ in \cite[Theorem 1.1.17]{CLS2011}), 
%\textbf{(flagged by AI, who says that CLS is actually over $\C$ and not over $\R$)},
so that $Y_{\Ah} = V_\R(I_{\Ah})$, the variety defined by the ideal $I_{\Ah}$; and in particular, $Y_{\Ah}$ is given explicitly by
\begin{align}
\label{eq:Y_binomial_locus}
    Y_{\Ah} &= \Big\{ \y = (y_a)_{a \in \A} \in \R^\A : \prod_{i=1}^k y_{a_i} = \prod_{j=1}^k y_{a'_j} \text{ whenever } \sum_{i=1}^k a_i = \sum_{j=1}^k a'_j \\
&\qquad\qquad\qquad\qquad\qquad\qquad\textrm{ with each }a_i,~a'_j\in\A \textrm{ and }k \ge 1 \Big\}.\notag
\end{align}
Via the induced graded isomorphism $\R[\y]/I_{\Ah} \xrightarrow{\sim} R$, each $f(\t) = \sum_{b \in k \cdot \A} c_b \t^b \in \R[\t^{k \cdot \A}]$ (identified with $u^k f(\t) \in R_k$) lifts to 
\begin{equation}\label{eq:deftildefysum}
\tilde{f}(\y) := \sum_{b \in k \cdot \A} c_b \prod_{a \in \A} y_a^{v_{a,b}} \in \R[\y]_k
\end{equation} 
for any choice of decompositions $b = \sum_{a \in \A} v_{a,b} a$ with $v_{a,b} \in \N$ and $\sum_{a \in \A} v_{a,b} = k$. Since any two lifts differ by an element of $(I_{\Ah})_k$, restricting to $Y_{\Ah}$ yields a well-defined degree-$k$ homogeneous polynomial function
\begin{equation}
\label{eq:induced_hat_f}
    \hat{f} : Y_{\Ah} \to \R, \qquad \y \mapsto \tilde{f}(\y),
\end{equation}
satisfying $\widehat{u \t^a}(\y) = y_a$ for each $a\in\A$. For any $g_1, g_2 \in R_N$ of the same degree $N \in \N$ with $\hat{g}_2 > 0$ on $(Y_{\Ah})_{\ge 0} \setminus \{0\}$, the degree-zero ratio $\hat{g}_1(\y)/\hat{g}_2(\y)$ depends only on the projective point $\xi = [\y] \in (X_\A)_{\ge 0}$ and is denoted by $\hat{g}_1(\xi)/\hat{g}_2(\xi)$. Similarly, the condition $\hat{f}(\y) > 0$ for $\y \in (Y_{\Ah})_{\ge 0} \setminus \{0\}$ depends only on $\xi = [\y] \in (X_\A)_{\ge 0}$, and we simply write $\hat{f}(\xi) > 0$ when no confusion arises.

\begin{proposition}[{\cite[Proposition 2.6]{ToricPolya}}]
\label{prop:copositive_char}
Let $\A \subset \Z^n$ be a nonempty finite set of lattice points, $k \in \N$, and $f \in \R[\t^{k \cdot \A}]$. Then $f \in \mathcal{C}_{k \cdot \A}^\algebraicInterior$ (with $\mathcal{C}_{k \cdot \A}$ as defined in \eqref{eqn: CkAdef}) if and only if $\hat{f}(\y) > 0$ for all $\y \in (Y_{\Ah})_{\ge 0} \setminus \{0\}$ (equivalently, $\hat{f}(\xi) > 0$ for all $\xi \in (X_\A)_{\ge 0}$).
\end{proposition}

\begin{corollary}
\label{prop:r_strictly_pos}
Let $e \in \N$. Suppose $r \in \R[\t^{e \cdot \A}]$ has strictly positive coefficients on $e \cdot \A$.  Then $r$ is strictly $\A$-copositive.
%, i.e., $\hat{r}(\xi) > 0$ for all $\xi \in (X_\A)_{\ge 0}$.
\end{corollary}

\begin{proof}
Write $r(\t) = \sum_{b \in e \cdot \A} r_b \t^b$ with each $r_b > 0$. For every $\y = (y_a)_{a \in \A} \in (Y_{\Ah})_{\ge 0} \setminus \{0\}$, there is some $a_0 \in \A$ with $y_{a_0} > 0$. Since $e a_0 \in e \cdot \A$ and all terms of $\hat{r}(\y)$ are nonnegative on $(Y_{\Ah})_{\ge 0}$, we have $\hat{r}(\y) \ge r_{e a_0} y_{a_0}^e > 0$.
Together with Definition \ref{def:A_copositive_intro} and Proposition \ref{prop:copositive_char}, we obtain the corollary readily.
\end{proof}

%\begin{proof} Note that $\R_+[\t^{e\cdot\A}]\subset\mathcal{C}_{e\cdot\A}$, 
%(nonnegative coefficients give nonnegative values on $(\R_+^n)^\algebraicInterior$), so 
%taking interiors in $\R[\t^{e\cdot\A}]$ gives $r\in\R_+[\t^{e\cdot\A}]^\algebraicInterior\subset\mathcal{C}_{e\cdot\A}^\algebraicInterior$.\end{proof}

%In other words, every Laurent polynomial in $\R[\t^{k \cdot \A}]$ with strictly positive coefficients on $k \cdot \A$ is necessarily strictly $\A$-copositive.

%===================================================================%
\section{Archimedean Representation Theorems}
\label{sec:graded_rep}
%===================================================================%

We first recall an Archimedean Representation Theorem for modules over $\R$-algebras that generalises the fundamental Kadison--Dubois Representation Theorem from real algebra \cite[Theorem 1.2]{Tan2025}. Let $V$ be a real vector space, and let $C\subset V$ be a cone in $V$ (throughout the paper, a \emph{cone} in $V$ is defined as an additively closed subset $C$ of $V$ such that $\R_+ \cdot C \subset C$ and $0 \in C$; in particular, $C$ is convex). 
Associated to $C$ is a translation-invariant quasiordering $\le_C$ on $V$ defined by $v \le_C v'$ if and only if $v' - v \in C$. An \emph{algebraic interior point} of $C$ is an element $w \in C$ such that for every $v\in V$, one has $v \le_C \lambda w$ for some real $\lambda > 0$. Equivalently, $w \in C$ is an algebraic interior point of $C$ if and only if $C + \R \cdot w = V$. 
Let $C^\circ$ denote the set of algebraic interior points of $C$. This notation is consistent with the earlier notation since $C^\algebraicInterior$ coincides with the Euclidean interior of $C$ in the special case when $V$ is finite dimensional over $\R$. 
Note that $C^\circ$ is always convex. 

\begin{remark}\label{re: vCCo}
Let $C\subseteq V$ be a cone in a vector space $V$ as above.  Then one easily checks that $v+C\subseteq C^\algebraicInterior$ for every $v\in C^\algebraicInterior $.
\end{remark}

Let $A$ be a commutative $\R$-algebra with multiplicative unit $1$. An \emph{$\R_+$-subsemialgebra} $S \subset A$ is a subset containing $\R_+ \cdot 1$ that is closed under addition and multiplication; $S$ is said to be \emph{archimedean} if $1 \in S^\algebraicInterior$. Let $G$ be an $A$-module and let $M \subset G$ be an \emph{$S$-subsemimodule} (i.e. a cone in $G$ satisfying $S \cdot M \subset M$). Let $w \in M^\algebraicInterior$. 
%A \emph{unital state} of $(G, M, w)$ is a $\R$-linear functional $\phi: G \to \R$ such that $\phi(s) \ge 0$ for all $s \in M$ and $\phi(w) = 1$. We let 
We let
\begin{align}
\label{eq:ungraded_mult_law}
\nonnegativeLocus_A(G, M, w):&=\{\phi : G \to \R 
%\text{ is a unital state of $(G, M, w)$}
\,\big|\, 
\phi\textrm{ is }\R\textrm{-linear},~\phi|_M \ge 0,~\phi(w) = 1,\textrm{ and }
\notag
\\
&\qquad\quad
    \phi(f \cdot s) = \phi(f \cdot w) \phi(s) \quad \text{for all } f \in A,\ s \in G
    \}.
\end{align}
Here $\phi|_M\geq 0$ means $\phi(s)\geq 0$ for all $s\in M$.

\begin{remark}\label{rem: psiAS1}
(i) When $S$ is archimedean, $\nonnegativeLocus_A(A, S, 1)$
is simply the set of (unital) $\R$-algebra homomorphisms $\psi:A\to\R$
such that $\psi\big|_{S}\geq 0$.

\medskip\noindent
(ii)  For each $\phi \in \nonnegativeLocus_A(G, M, w)$, we have an associated $\R$-linear functional $\pointBelow{\phi} : A \to \R$ given by $\pointBelow{\phi}(f) := \phi(f \cdot w)$. Then $\pointBelow{\phi}(S) = \phi(S \cdot w) \subset \phi(M) \subset \R_+$ and $\pointBelow{\phi}(1) = \phi(1 \cdot w) = \phi(w) = 1$. Moreover, for all $f,g\in A$, upon 
setting $s = g \cdot w$ in \eqref{eq:ungraded_mult_law}, we get $\pointBelow{\phi}(f\cdot g)=\phi(f\cdot g\cdot w)=
\phi(f\cdot w)\phi(g\cdot w)
= \pointBelow{\phi}(f)\pointBelow{\phi}(g)=\pointBelow{\phi}(f\cdot 1)\pointBelow{\phi}(g)
$. 
Thus $\pointBelow{\phi} \in \nonnegativeLocus_A(A, S, 1)$.

\medskip\noindent
(iii) With $\phi$ and $\phi'$ as above, one sees that $\phi'(f)\cdot \phi(s)=\phi(f\cdot s)$ for all $f\in A$ and $s\in G$.
\end{remark}

\begin{theorem}[{\cite[Theorem 1.2]{Tan2025}}]
\label{thm:tan_ungraded}
Let $G$ be a module over a commutative $\R$-algebra $A$, let $M \subset G$ be a subsemimodule over an archimedean $\R_+$-subsemialgebra $S$ of $A$, and let $w \in M^\algebraicInterior$. If $s \in G$ satisfies $\phi(s) > 0$ for all $\phi \in \nonnegativeLocus_A(G, M, w)$, then $s \in M^\algebraicInterior$.
\end{theorem}

We remark that setting $G = A$ in Theorem \ref{thm:tan_ungraded} recovers the Kadison--Dubois Representation Theorem (see the statement in \cite[Theorem 6.1]{BurgdorfScheidererSchweighofer2012}). Setting $(A, S) = (\R, \R_+)$ in Theorem \ref{thm:tan_ungraded} also recovers the contrapositive of a hyperplane separation theorem from convex geometry due to Eidelheit \cite{Eidelheit1936} and Kakutani \cite{Kakutani1937} (see \cite[Corollary III.1.7]{Barvinok2002} and \cite[\S 17.1, p.~177]{Koethe1969} for textbook expositions).

%===================================================================%
\paragraph{A Graded Archimedean Representation Theorem.}
%===================================================================%

Let $R = \bigoplus_{k=0}^\infty R_k$ be an $\N$-graded commutative $\R$-algebra with $1 \in R_0$ and $R_k\cdot R_l\subset R_{k+l}$ for all $k,l\in\N$.  Let $P = \bigoplus_{k=0}^\infty P_k$ be a graded $\R_+$-subsemialgebra of $R$ (so that each $P_k \subset R_k$ is a cone, $\R_+ \cdot 1 \subset P_0$, and $P_k \cdot P_l \subset P_{k+l}$ for all $k,l\in\N$).
Consider the polynomial ring $\R[T] = \bigoplus_{k=0}^\infty \R T^k$ (with the natural $\N$-grading induced by the 
indeterminate $T$), and 
endow $\R[T]$ 
%$\R[T] = \bigoplus_{k=0}^\infty \R T^k$ ($\deg T = 1$) 
with the graded subsemiring
%positive semiring 
$\R_+[T] := \bigoplus_{k=0}^\infty \R_+ T^k$.

Fix an integer $e \ge 1$. For $0\neq r \in P_e$, we let $\nonnegativeLocus^{\mathrm{gr}}(R, P, r)$ be the following set of (unital) graded $\R$-algebra homomorphisms given by
\begin{equation}
\label{eq:gr_state_space_def}
    \nonnegativeLocus^{\mathrm{gr}}(R, P, r) := \left\{ \Phi \in \Hom_{\mathrm{Gr}\R\text{-}\mathrm{Alg}}\big(R, \R[T]\big) : \Phi(P) \subset \R_+[T],\ \Phi(r) = T^e \right\}.
\end{equation}
Let 
\begin{equation}\label{eq:defRhatePhate}
R^{(e)} := \bigoplus_{m=0}^\infty R_{me}\quad\textrm{and}\quad P^{(e)} := \bigoplus_{m=0}^\infty P_{me}
\end{equation} 
denote the $e$-th Veronese subalgebra and associated %positive 
subsemialgebra respectively.

\begin{definition} Let $R,\,P,\, R^{(e)},\, P^{(e)},\, 0\neq r\in P_e$ (with $e\geq 1$) be as above.  
We say that $(R, P)$ is \emph{$e$-th root closed with respect to $r$} if every graded $\R$-algebra homomorphism $\Phi_0 : R^{(e)} \to \R[T^e]$ satisfying $\Phi_0(P^{(e)}) \subset \R_+[T^e]$ and $\Phi_0(r) = T^e$ extends to some $\Phi \in \nonnegativeLocus^{\mathrm{gr}}(R, P, r)$.
\end{definition}

Next we fix an integer $d\geq 0$ and introduce a shift on the gradings of $R$ and $P$ given by
\begin{align}\label{eq:defRdk}
R(d)& = \bigoplus_{k=0}^\infty R(d)_k \quad\textrm{with }R(d)_k := R_{k+d},\quad\textrm{and}\\
P(d)& = \bigoplus_{k=0}^\infty P(d)_k \quad\textrm{with }P(d)_k := P_{k+d}.
\end{align}

Note that $R(d)$ forms a graded $R$-module (with the $R$-action on 
$R(d)$ induced by the multiplication on $R$).  Similarly $P(d)$ forms a
graded $P$-subsemimodule (of $R(d)$).
%Let $R(d) = \bigoplus_{k=0}^\infty R(d)_k$ with $R(d)_k := R_{k+d}$ be the \emph{shifted graded $R$-module}, with graded $P$-subsemimodule $P(d)_k := P_{k+d}$.
Let $R_r$ and $R(d)_r$ denote the localizations of $R$ and $R(d)$ at $r$.
We recall the \emph{homogeneous localizations} of $R$ and $R(d)$ at $r \in P_e$ as follows (see e.g. \cite[p. 76 and p. 116]{Hartshorne1977}):
\begin{align}
    R_{(r)} &:= \left\{ \frac{q}{r^m} \in R_r : m \in \N,\ q \in R_{me} \right\}, \label{eq: defRr} \\
    P_{(r)} &:= \left\{ \frac{q}{r^m} \in R_{(r)} : m \in \N,\ q \in P_{me} \right\}, \label{eq:R_P_loc_def} \\
    R(d)_{(r)} &:= \left\{ \frac{q}{r^m} \in R(d)_r : m \in \N,\ q \in R_{me+d} \right\}, \label{eq:Rd_def} \\
    P(d)_{(r)} &:= \left\{ \frac{q}{r^m} \in R(d)_{(r)} : m \in \N,\ q \in P_{me+d} \right\}. \label{eq:Rd_Pd_loc_def}
\end{align}

\begin{remark}\label{def: RrPrRdrPdr}
Note that $R_{(r)}$ forms a commutative $\R$-algebra, and 
$P_{(r)}$ is an $\R_+$-subsemialgebra of $R_{(r)}$.  In addition, $R(d)_{(r)}$ forms an $R_{(r)}$-module, and
$P(d)_{(r)}$ is a $P_{(r)}$-subsemimodule of the $R_{(r)}$-module $R(d)_{(r)}$.
\end{remark}

\begin{theorem}[Graded Archimedean Representation Theorem]
\label{thm:graded_rep}
Let $R = \bigoplus_{k=0}^\infty R_k$ be an $\N$-graded commutative $\R$-algebra, and let $P = \bigoplus_{k=0}^\infty P_k$ be a graded $\R_+$-subsemialgebra of $R$ with each $P_k \subset R_k$.
%Let $R$ be an $\N$-graded commutative $\R$-algebra, let $P \subset R$ be a graded $\R_+$-subsemialgebra, and let $r \in P_e^\algebraicInterior$ for some fixed integer $e \ge 1$. 
Let $0\neq r \in P_e^\algebraicInterior$ for some fixed integer $e \ge 1$. 
Assume that
\begin{enumerate}[(i)]
\item $1 \in P_0^\algebraicInterior$ and
$P_k^\algebraicInterior \neq \emptyset$ for all integers $k\geq 1$;
%$k \in \N$;
\item $P_k^\algebraicInterior \cdot P_l^\algebraicInterior \subset P_{k+l}^\algebraicInterior$ for all $k, l \in \N$; and
\item $(R, P)$ is $e$-th root closed with respect to $r$.
\end{enumerate}
Then for every $d \in \N$ and every $p \in R_d$ satisfying $\Phi(p)/T^d > 0$ for all $\Phi \in \nonnegativeLocus^{\mathrm{gr}}(R, P, r)$, there exists $m_0 \in \N$ such that 
$r^m p \in P_{me + d}^\algebraicInterior$ 
for all integers $m \ge m_0$.
\end{theorem}

\begin{proof}  We let $p \in R_d$ (with $d
\in\N$) be such that 
\begin{equation}\label{eq: PhipTdpositive}
\dfrac{\Phi(p)}{T^d} > 0\quad\textrm{for all }\Phi \in \nonnegativeLocus^{\mathrm{gr}}(R, P, r).
\end{equation}
By assumption (i), we may choose an element $u_0 \in P_d^\algebraicInterior$. Set 
\begin{equation}\label{eq: defAPGMRdPdr}
A := R_{(r)},~~S := P_{(r)},~~G := R(d)_{(r)},~~M := P(d)_{(r)},\textrm{ and }w :=\dfrac{ u_0 }{r^0 }\in M
\end{equation}
(cf. \eqref{eq: defRr},  \eqref{eq:R_P_loc_def}, \eqref{eq:Rd_def}, \eqref{eq:Rd_Pd_loc_def}). Since $0\neq r \in P_e^\algebraicInterior$, $u_0 \in P_d^\algebraicInterior$, $1 \in P_0^\algebraicInterior$ (by assumption (i)) and $P_k^\algebraicInterior \cdot P_l^\algebraicInterior \subset P_{k+l}^\algebraicInterior$ for all $k, l \in \N$ (by assumption (ii)), it follows from induction on $m$ that $r^m \in P_{me}^\algebraicInterior$ and $r^m u_0 \in P_{me+d}^\algebraicInterior$ for all $m \in \N$, as well as $u_0^e \in P_{de}^\algebraicInterior$. 
%\textbf{(flagged by AI, who says `what if $m = 0$?`. We may need to just postulate that $P_0 = \R_+$)}. 
Thus, for every $q/r^m \in A$ (with $q \in R_{me}$) and every $g/r^m \in G$ (with $g \in R_{me+d}$), there exist $\lambda_1, \lambda_2 > 0$ such that $\lambda_1 r^m - q \in P_{me}$ and $\lambda_2 r^m u_0 - g \in P_{me+d}$.  Upon dividing by $r^m$, it follows that $q/r^m\le_{P_{(r)}} \lambda_1\cdot 1$ and 
$g/r^m\le_{ P(d)_{(r)}}\lambda_2 u_0/r^0=\lambda_2 w$.  Together with \eqref{eq: defAPGMRdPdr} and since $q/r^m \in A$ and $g/r^m \in G$ are arbitrary, 
we conclude that 
\begin{equation}\label{eq:1SowMo}
1 \in S^\algebraicInterior \textrm{ (so that }S \subset A\textrm{ is archimedean), and }w \in M^\algebraicInterior.
\end{equation}

Take an arbitrary $\phi \in \nonnegativeLocus_A(G, M, w)$, and let $\pointBelow{\phi} \in \nonnegativeLocus_A(A, S, 1)$ be the induced $\R$-linear functional on $A$ as given in Remark \ref{rem: psiAS1} (i.e.\ $\phi'(f)=\phi(f\cdot w)$ for all $f\in A$). With $R^{(e)}$ as in \eqref{eq:defRhatePhate}, the map $\Phi_0 : R^{(e)} \to \R[T^e]$ defined on homogeneous components by
\begin{equation}\label{eq: Phi0adef}
    \Phi_0(a) := \pointBelow{\phi}\left(\frac{a}{r^m}\right) T^{me} \qquad (a \in R_{me})
\end{equation}
is a graded $\R$-algebra homomorphism satisfying $\Phi_0(P^{(e)}) \subset \R_+[T^e]$ and $\Phi_0(r) = T^e$. By assumption (iii), $(R, P)$ is $e$-th root closed with respect to $r$, and it follows that $\Phi_0$ extends to some $\Phi \in \nonnegativeLocus^{\mathrm{gr}}(R, P, r)$.

First, since $u_0\in P_d^\algebraicInterior\subseteq P_d$ and $\Phi(P)\subseteq \R_+[T]$, it follows that
\begin{equation}\label{eq: Phiu0geq0}
 \dfrac{\Phi(u_0)}{T^d} \geq 0.
\end{equation}
Next, since $u_0^e \in P_{de}^\algebraicInterior$ and $r^d \in R_{de}$, it follows that there exists some $\delta > 0$ such that $u_0^e - \delta r^d \in P_{de}$, so that as in \eqref{eq: Phiu0geq0}, we have
$\Phi(u_0^e - \delta r^d)\in
\R_+[T]$, and it follows that
\begin{equation}\label{eq: PhiuTdedeltageq0}
  \Big(\dfrac{\Phi(u_0)}{T^{d}} \Big)^{e}-\delta=\dfrac{\Phi(u_0)^e-\delta T^{de}  }{T^{de}} =
 \dfrac{  \Phi(u_0^e - \delta r^d)}{T^{de}}
 \geq 0.
\end{equation}
Together with \eqref{eq: Phiu0geq0}, it follows readily that 
\begin{equation}\label{eq:Phiu0positive}
    \dfrac{\Phi(u_0)}{T^d} > 0.
\end{equation} 
From \eqref{eq: Phi0adef} and \eqref{eq:Phiu0positive} (or \eqref{eq: PhiuTdedeltageq0} alternatively), we have
\begin{equation}\label{eq: phiu0postiive}
\pointBelow{\phi}\big(\dfrac{u_0^e }{ r^d}\big) = \dfrac{\Phi_0( u_0^e ) }{ T^{de}} =\big(\dfrac{\Phi(u_0)}{T^d}\big)^e > 0.
\end{equation}
From the identity $ u_0^e \cdot p= (u_0^{e-1} p) \cdot u_0 $ in $R_{de+d}$, we get the associated identity in the $A$-module $G$ given by 
\begin{equation}\label{eq: u0erdidentity}
\frac{u_0^e}{r^d} \cdot \frac{p}{r^0}=
    \frac{u_0^{e-1} p}{r^d} \cdot \frac{u_0}{r^0}\quad\textrm{with } \frac{u_0^e}{r^d},~ \frac{u_0^{e-1} p}{r^d}\in A.
\end{equation}
Thus by Remark \ref{rem: psiAS1}(iii) and applying $\phi$ to both sides of \eqref{eq: u0erdidentity}, we have
\begin{equation}\label{eq: phiu0erdidentity}
  \pointBelow{\phi}\left(\frac{u_0^e}{r^d}\right) \phi\left(\frac{p}{r^0}\right) = \pointBelow{\phi}\left(\frac{u_0^{e-1} p}{r^d}\right) \phi\left(\frac{u_0}{r^0}\right) =\pointBelow{\phi}\left(\frac{u_0^{e-1} p}{r^d}\right),
\end{equation}
where the last equality follows from the fact that $\phi\in \nonnegativeLocus_A(G, M, w)$ (so that $\phi(u_0/r^0)=\phi(w)=1$).  From \eqref{eq: PhipTdpositive},
\eqref{eq: Phi0adef} and \eqref{eq:Phiu0positive}, we have
\begin{equation}\label{eq: phiprimeurpostiive}
    \pointBelow{\phi}\left(\frac{u_0^{e-1} p}{r^d}\right)  = \frac{\Phi_0(u_0^{e-1} p)}{T^{de}} = \left(\frac{\Phi(u_0)}{T^d}\right)^{e-1} \cdot\frac{\Phi(p)}{T^d} > 0.
\end{equation}
By combining \eqref{eq: phiu0postiive}, \eqref{eq: phiu0erdidentity} and \eqref{eq: phiprimeurpostiive}, we conclude that
$\phi(p/r^0) > 0$. Since $\phi \in \nonnegativeLocus_A(G, M, w)$ is arbitrary, it follows from 
Remark \ref{def: RrPrRdrPdr} and \eqref{eq:1SowMo} that we may apply Theorem~\ref{thm:tan_ungraded} (with $A,\,S,\,G,\,M,\,w$ as given in \eqref{eq: defAPGMRdPdr}) to conclude that $p/r^0 \in M^\algebraicInterior$. In particular, $(p - \epsilon u_0)/r^0 \in M = P(d)_{(r)}$ for some $\epsilon > 0$, so that $(p - \epsilon u_0)/r^0 = q/r^n$ for some $n \in \N$ and $q \in P_{ne+d}$. Hence $r^l(r^n(p - \epsilon u_0) - q) = 0$ in $R_{(n+l)e+d}$ for some $l \in \N$. Upon letting $m_0 := n + l$, it follows that for all $m \ge m_0$, we have
\[
    r^m p = \epsilon r^m u_0 + r^{m - m_0 + l} q \in \epsilon r^m u_0 + P_{me+d} \subset P_{me+d}^\algebraicInterior,
\]
where the last inclusion follows from Remark \ref{re: vCCo} and the fact that 
$\epsilon r^m u_0 \in P_{me+d}^\algebraicInterior$ (by assumption (ii)).
\end{proof}

%===================================================================%
\section{Proof of the Main Result}
\label{sec:proof_main}
%===================================================================%

Let $\A \subset \Z^n$ be a nonempty finite set of lattice points.  Throughout this section, we let 
\begin{equation} \label{eq:RPoplusRkPk}
(R, P)=\Big(\bigoplus_{k=0}^\infty R_k,\,\bigoplus_{k=0}^\infty P_k \Big),\textrm{ with }R_k= u^k \R[\t^{k \cdot \A}]\textrm{ and }P_k=u^k \R_+[\t^{k \cdot \A}],
\end{equation} 
%$\displaystyle (R, P)=(\bigoplus_{k=0}^\infty R_k,\,\bigoplus_{k=0}^\infty P_k )$, with each $R_k= u^k \R[\t^{k \cdot \A}] $ and $P_k=u^k \R_+[\t^{k \cdot \A}] $,
be the pair of graded $\R$-algebra and graded $\R_+$-subsemialgebra in \eqref{eq:RtPtdef} and \eqref{eq:R_and_P_toric}. As in Section \ref{sec:preliminaries}, we also identify each $f \in \R[\t^{k \cdot \A}]$ with $u^k f \in R_k$, under which $\R_+[\t^{k \cdot \A}]$ and $\R_+[\t^{k \cdot \A}]^\algebraicInterior$ correspond to $P_k$ and $P_k^\algebraicInterior$ respectively. 
Recall also from \eqref{eq:defRtAinterior} that $f\in 
P_k^\algebraicInterior$ if and only if $f$ has strictly positive coefficients on $k \cdot \A$.

To facilitate the ensuing discussion, we are going to verify
that the pair $(R,P)$ in \eqref{eq:RPoplusRkPk} satisfies the three hypotheses of Theorem \ref{thm:graded_rep}.  
First, since $\sum_{b \in k \cdot \A} u^k \t^b \in P_k^\algebraicInterior$ for all integers $k\geq 1$ (cf. \eqref{eq:defRtAinterior}) and $1\in P_0^\algebraicInterior =\R_+^\algebraicInterior$ (cf. \eqref{eq:RtPtdef}), it follows that $(R, P)$ satisfies Assumption (i) of Theorem \ref{thm:graded_rep}, i.e.,
\begin{equation} \label{eq:Asssumptioni}
1\in P_0^{\algebraicInterior} \textrm{ and } P_k^\algebraicInterior \neq \emptyset \quad \text{for all integers } k\geq 1.
\end{equation} 
Next, since $(k \cdot \A) + (l \cdot \A) = (k + l) \cdot \A$, it follows readily that if $f\in P_k$ and $g\in P_l$ have strictly positive coefficients on $k\cdot \A$ and $l\cdot \A$ respectively, then $f\cdot g$ will have strictly positive coefficients on $(k + l) \cdot \A$.  Together with \eqref{eq:defRtAinterior}, it follows that $(R, P)$ also satisfies Assumption (ii) of Theorem \ref{thm:graded_rep}, i.e.,
\begin{equation}\label{eq: PkcircPlcircsubset}
    P_k^\algebraicInterior \cdot P_l^\algebraicInterior \subset P_{k+l}^\algebraicInterior\quad\textrm{for all }k, l \in \N. 
%    \textrm{ and }P_k^\algebraicInterior \neq \emptyset\quad\textrm{for all }k\in\N
\end{equation}

Fix $e \ge 1$ and an $r\in \R[\t^{e \cdot \A}]$ with strictly positive coefficients on $e \cdot \A$ (i.e., $r\in P_e^\algebraicInterior$).
%$r \in \R_+[\t^{e \cdot \A}]^\algebraicInterior = P_e^\algebraicInterior$. 
By Corollary~\ref{prop:r_strictly_pos}, $\hat{r}(\xi) > 0$ for all $\xi \in (X_\A)_{\ge 0}$. Thus each projective point $\xi \in (X_\A)_{\ge 0}$ induces a $\Phi_\xi \in \nonnegativeLocus^{\mathrm{gr}}(R, P, r)$ defined on homogeneous components $R_k$ ($k \in \N$) by
\begin{equation}
\label{eq:Phi_xi_def}
    \Phi_\xi(f) := \frac{\hat{f}(\xi)}{\hat{r}(\xi)^{k/e}} T^k \qquad (f \in R_k),
\end{equation}
where $\hat{f}(\xi) / \hat{r}(\xi)^{k/e} := \hat{f}(\y) / \hat{r}(\y)^{k/e}$ for any representative $\y \in (Y_{\Ah})_{\ge 0} \setminus \{0\}$ satisfying $[\y]=\xi$.
Note that for a given $f\in R_k$, the value of $\Phi_\xi(f)$
does not depend on the choice of 
$\y$ (with $ [\y]=\xi$) by homogeneity of $\hat{f}$ (of degree $k$ in the $y_a$'s) and $\hat{r}$ (of degree $e$ in the $y_a$'s). We also remark that one easily checks from \eqref{eq:Phi_xi_def} that $\Phi_\xi(P)\subseteq \R_{+}[T]$
and $\Phi_\xi(r)=T^e$, so that $\Phi_\xi \in \nonnegativeLocus^{\mathrm{gr}}(R, P, r)$.  For the pair $(R,P)$ in \eqref{eq:RPoplusRkPk} and an integer $e\geq 1$, we also recall the Veronese subalgebra $R^{(e)} = \bigoplus_{m=0}^\infty R_{me}$ and the associated subsemialgebra $P^{(e)} = \bigoplus_{m=0}^\infty P_{me}$ in \eqref{eq:defRhatePhate}.  Now we verify that $(R, P, r)$ also satisfies Assumption (iii) of Theorem \ref{thm:graded_rep}:

\begin{lemma}
\label{lem:toric_ring_states}
Let $e \ge 1$, and let $r\in \R[\t^{e \cdot \A}]$ have strictly positive coefficients on $e \cdot \A$.
%(i.e., $r\in P_e^\algebraicInterior$ when identified with $u^e r$).  Let $R^{(e)} = \bigoplus_{m=0}^\infty R_{me}$ and $P^{(e)} = \bigoplus_{m=0}^\infty P_{me}$ be as in \eqref{eq:defRhatePhate}, where the $R_{me}$'s and $P_{me}$'s are as in \eqref{eq:RPoplusRkPk}.
Then for every graded $\R$-algebra homomorphism $\Phi_0 : R^{(e)} \to \R[T^e]$ satisfying $\Phi_0(P^{(e)}) \subset  \R_+[T^e]$ and $\Phi_0(r) = T^e$, there exists $\xi \in (X_\A)_{\ge 0}$ such that 
$$
\Phi_0=\Phi_{\xi }\big|_{ R^{(e)} } .$$
In particular, $(R, P)$ is $e$-th root closed with respect to $r$. 
\end{lemma}

\begin{proof}  
Let $\Phi_0 : R^{(e)} \to \R[T^e]$ be any graded $\R$-algebra homomorphism satisfying 
\begin{equation}
\label{eq:Phi0Per1}
\Phi_0(P^{(e)}) \subset  \R_+[T^e]\textrm{~~and~~}\Phi_0(r) = T^e.
\end{equation}
%$\Phi_0(P^{(e)}) \subset  \R_+[T^e]$ and $\Phi_0(r) = T^e$. 
For each $a \in \A$ (so that $(u \t^a)^e\in P_e$ and $\Phi_0((u \t^a)^e)$ is well-defined), we write 
\begin{equation}
\label{eq:Phi0ca}
\Phi_0((u \t^a)^e) = c_a T^e\textrm{~~with }c_a \geq 0.
\end{equation}
Now we set 
\begin{equation}
\label{eq:yay}
y_a := \sqrt[e]{c_a} \ge 0 ~~(\textrm{so that }c_a=y_a^e)\textrm{~~and~~}\y := (y_a)_{a \in \A} \in \R_+^\A.
\end{equation}
Similar to \eqref{eq:Phi0ca}, for any $m \in \N$ and any $b = \sum_{i=1}^{me} a_i \in (me) \cdot \A$ (with each $a_i \in \A$), we have $u^{me} \t^b\in P_{me}$, and we write 
\begin{equation}
\label{eq:Phi0cbme}
\Phi_0(u^{me} \t^b)  = c_b T^{me}\textrm{~~with }c_b\geq 0.
\end{equation}
By applying $\Phi_0$ to both sides of the equality $(u^{me} \t^b)^e= (u^{me} \t^{\sum_{i=1}^{me}a_i})^e  = \prod_{i=1}^{me} (u \t^{a_i})^e$ in $R_{me^2}$ and using \eqref{eq:Phi0ca} and \eqref{eq:yay}, we get 
\begin{equation}
\label{eq:cbcaiyaie}
c_b^e T^{me^2} =(\prod_{i=1}^{me} c_{a_i}) T^{me^2}  =(\prod_{i=1}^{me} y_{a_i}^e) T^{me^2}.
\end{equation}
Upon taking the nonnegative $e$-th roots of the coefficients of both sides of \eqref{eq:cbcaiyaie}, we get
$c_b=\prod_{i=1}^{me} y_{a_i}$.  Together with \eqref{eq:Phi0cbme}, we have
\begin{equation}
\label{eq:Phi0metbprodyai}
\Phi_0(u^{me} \t^b)  = (\prod_{i=1}^{me} y_{a_i}) T^{me}.
\end{equation}
Next we are going to use \eqref{eq:Y_binomial_locus} to show that $\y\in Y_{\Ah} $ (with $\y= (y_a)_{a \in \A}$ as in \eqref{eq:yay}).  Suppose $\sum_{i=1}^k a_i = \sum_{j=1}^k a'_j $ in $k \cdot \A$ (with each $a_i$, $a'_j\in  \A $
and $k\in\N$).  Then, similar to the arguments in \eqref{eq:Phi0cbme} to \eqref{eq:Phi0metbprodyai}, by applying $\Phi_0$ to both sides of the equality 
\begin{equation}
\label{eq:produtaieequal}
\prod_{i=1}^k (u \t^{a_i})^e = u^{ke} (\t^{\sum_{i=1}^k a_i} )^e= u^{ke} (\t^{\sum_{j=1}^k a'_j })^e
= \prod_{j=1}^k (u \t^{a'_j})^e
\end{equation}
and then taking the nonnegative $e$-th roots of the coefficients of the resulting monomials, one gets 
$\prod_{i=1}^k y_{a_i} = \prod_{j=1}^k y_{a'_j}$ (cf. \eqref{eq:Phi0metbprodyai}). Together with \eqref{eq:Y_binomial_locus}, it follows that 
$\y= (y_a)_{a \in \A} \in Y_{\Ah}$. In addition, since each $y_a\geq 0$ 
(cf. \eqref{eq:yay}), it also follows that 
$\y \in (Y_{\Ah})_{\ge 0}$.  
By \eqref{eq:Phi0metbprodyai}, \eqref{eq:deftildefysum}, 
\eqref{eq:induced_hat_f} and 
$\R$-linearity of $\Phi_0$, one has
\begin{equation}
\label{eq:Phi0fhatfy}
\Phi_0(f) = \hat{f}(\y) T^{me}\quad\textrm{for all }f\in R_{me}\textrm{ and }m\in\N.
\end{equation}
By using \eqref{eq:Phi0Per1} and taking 
$m = 1$ and $f = r$ in \eqref{eq:Phi0fhatfy}, one has 
\begin{equation}
\label{eq:rhaty1}
\hat{r}(\y) = 1.
\end{equation}
It follows that $\y \neq 0$, and thus we get a well-defined projective point $\xi := [\y] \in (X_\A)_{\ge 0}$ (cf. \eqref{eq: nonnegpartsXYXdef}).
For this $\xi$, let $\Phi_\xi $ be the induced element in $\nonnegativeLocus^{\mathrm{gr}}(R, P, r)$ as given in  
\eqref{eq:Phi_xi_def}.  Then it follows from \eqref{eq:Phi_xi_def}, \eqref{eq:Phi0fhatfy} and 
\eqref{eq:rhaty1} that  
\begin{equation}
\label{eq:Phi0Phixirestriction}
\Phi_0=\Phi_\xi\Big|_{ R^{(e)} } .
\end{equation}
Finally, since the graded $\R$-algebra homomorphism $\Phi_0 : R^{(e)} \to \R[T^e]$ satisfying 
\eqref{eq:Phi0Per1} is arbitrary and the associated $\Phi_\xi $ in \eqref{eq:Phi0Phixirestriction} lies in $\nonnegativeLocus^{\mathrm{gr}}(R, P, r)$, it follows that
$(R, P)$ is $e$-th root closed with respect to $r$.
\end{proof}

\begin{corollary}
\label{coro: PhiPhixiunique}
Let $e \ge 1$ and $r \in P_e^\algebraicInterior$. 
Then every $\Phi \in \nonnegativeLocus^{\mathrm{gr}}(R, P, r)$ is of the form $\Phi = \Phi_\xi$ for a unique projective point $\xi \in (X_\A)_{\ge 0}$.
\end{corollary}

\begin{proof}
Let
$\Phi \in \nonnegativeLocus^{\mathrm{gr}}(R, P, r)$. By applying Lemma \ref{lem:toric_ring_states} to $\Phi_0 := \Phi|_{R^{(e)}}$, we get a projective point
$\xi\in (X_\A)_{\ge 0} $ such that 
\begin{equation}
\label{eq:Phi0PhirestrictRe}
 \Phi|_{R^{(e)}}=  \Phi_\xi|_{R^{(e)}}.
\end{equation}
Together with the fact that
both $\Phi $ and $\Phi_{\xi}$ are in $\nonnegativeLocus^{\mathrm{gr}}(R, P, r)$, it follows that
for each $a\in\A$, we have 
\begin{equation}
\label{eq:Phiutaeequality}
 (\Phi(u \t^a))^e=\Phi((u \t^a)^e)=\Phi_{\xi}((u \t^a)^e) =(\Phi_{\xi}(u \t^a))^e,
\end{equation}
and both $\Phi(u\t^a) $ and $\Phi_{\xi}(u\t^a)$ are in
$\R_+\cdot T$. Thus upon taking the nonnegative $e$-th roots of the coefficients of both sides of \eqref{eq:Phiutaeequality}, we get $\Phi(u \t^a)=\Phi_{\xi}(u \t^a)$.
Together with the fact that $R$ is generated in degree $1$ by $\{u \t^a : a \in \A\}$, it follows that $\Phi = \Phi_\xi$ on $R$.

Finally for the uniqueness part, suppose $\Phi_\xi=\Phi_{\xi'}$
in $ \nonnegativeLocus^{\mathrm{gr}}(R, P, r)$ for some 
$\xi,\, \xi'\in (X_\A)_{\ge 0}$.  Let 
$0\neq \y=(y_a)_{a\in\A}
\in (Y_{\Ah})_{\ge 0}$ (resp. $0\neq \y'=(y'_a)_{a\in\A}
\in (Y_{\Ah})_{\ge 0}$) be the uniquely normalized point such that 
$ [\y]=\xi $ (resp. $ [\y']=\xi' $) and $\hat{r}(\y) = 1$ (resp. $\hat{r}(\y') = 1$). 
Then together with \eqref{eq:deftildefysum} and 
\eqref{eq:Phi_xi_def}, it follows that
\begin{equation}
\label{eq:PhiutayTPhixiandprime}
y_aT= \Phi_\xi(u \t^a)=\Phi_{\xi'}(u \t^a)  =y'_aT
\quad
\textrm{for all }a \in \A.
\end{equation}
Hence we have $\y=\y'$, which implies that $\xi=\xi'$, and we have finished the proof of the corollary.  
\end{proof}
%\textbf{Is the above proof too dense, or is the notation inevitable?}

\medskip\noindent
We are ready to complete the proof of Theorem \ref{thm:main} as follows:

\begin{proof}[Proof of Theorem~\ref{thm:main}]
Let $\A \subset \Z^n$ be a nonempty finite set of lattice points, and let $r \in \R[\t^{e \cdot \A}]$ (with $e\geq 1$)
have strictly positive coefficients on $e \cdot \A$ (so that $r\in P_e^\algebraicInterior$).
Let $p \in 
%\mathcal{C}_{d \cdot \A}^\algebraicInterior \subset
\R[\t^{d \cdot \A}]$ (with $d\geq 0$) be strictly $\A$-copositive, identified with $u^d p \in R_d$. By Proposition~\ref{prop:copositive_char} and Corollary~\ref{prop:r_strictly_pos}, we have
\begin{equation}
\label{eq:pxipositiverxipositive}
\hat{p}(\xi) > 0 \textrm{ and }\hat{r}(\xi) > 0
\quad\textrm{for all }\xi \in (X_\A)_{\ge 0}.
\end{equation}
As observed in \eqref{eq:Asssumptioni} and \eqref{eq: PkcircPlcircsubset} above, Assumptions (i) and (ii) of Theorem \ref{thm:graded_rep} are satisfied.
By Lemma~\ref{lem:toric_ring_states}, $(R, P)$ is $e$-th root closed with respect to $r$, so that Assumption (iii) of Theorem \ref{thm:graded_rep} is also satisfied.  In addition, it follows from Corollary \ref{coro: PhiPhixiunique} that every $\Phi \in \nonnegativeLocus^{\mathrm{gr}}(R, P, r)$ is of the form $\Phi = \Phi_\xi$ for some $\xi \in (X_\A)_{\ge 0}$, so that, together with \eqref{eq:Phi_xi_def} and \eqref{eq:pxipositiverxipositive}, we have 
\[
   \frac{\Phi(p)}{T^d}= \frac{\Phi_\xi(p)}{T^d} = \frac{\hat{p}(\xi)}{\hat{r}(\xi)^{d/e}} > 0.
\]
Hence we may apply 
Theorem~\ref{thm:graded_rep} to conclude that there exists $m_0 \in \N$ such that $r^m p \in P_{me+d}^\algebraicInterior = \R_+[\t^{(me+d) \cdot \A}]^\algebraicInterior$ (or equivalently, $r^m p$ has strictly positive coefficients on $(me+d) \cdot \A$) for all integers $m \ge m_0$.
\end{proof}

\begin{remark} (Open Problem) Theorem \ref{thm:main} assumes that the uniform denominator $r\in\R[\t^{e\cdot \A}]$ has strictly positive coefficients on $e\cdot \A$.  In the classical simplex case where $\A$ is the standard basis of $\Z^n$, an implicit characterization for those $r$'s that can serve as uniform denominators was given by Scheiderer--Tan in 
\cite{ScheidererTan2017} in terms of eventual positivity of coefficients of powers of $r$, while an explicit characterization was obtained in \cite{TanTo2018}. (See also  \cite{To2022} for a characterization of the eventual positivity of the coefficients of powers of $r$ in the case when $\A$ is the set of lattice points of a smooth lattice polytope.) It remains an open problem to give an explicit characterization of all Laurent polynomials $r\in\R[\t^{e\cdot \A}]$ which can serve as uniform denominators in the general toric setting of Theorem \ref{thm:main} for an arbitrary nonempty set $\A\subseteq \Z^n$.
\end{remark}

\subsection*{AI disclosure.}  
During the late stage of this project,
%preparing this manuscript, 
the authors used Gemini 4 Neon 
%and, to a lesser extent, the free version of ChatGPT—
to synthesise earlier written drafts, 
%refine the exposition, 
formulate some of the theorem statements and furnish some proofs.
%check for errors, 
%and assist in formulating hypotheses, proofs, and theorems
Notably, AI assisted in formulating the Graded Archimedean Representation Theorem (Theorem~\ref{thm:graded_rep}) in terms of the concept of $e$-th root closure. 
All AI-assisted content has been thoroughly verified and corrected by the authors, who take full responsibility for the final version of the manuscript and the correctness of all results.

\subsection*{Acknowledgements.}  The authors would like to express their thanks to M\'at\'e Telek for generously sharing his ideas and his participation in the early stage of this project.

\bibliographystyle{amsplain}
\bibliography{ToricALCO}

\end{document}